\documentclass[12pt,a4paper]{article}
\usepackage[margin=2.5cm]{geometry}
\usepackage{amsmath,amssymb,amsthm,indentfirst}
\usepackage{enumitem,booktabs}
\usepackage[unicode,hidelinks]{hyperref}
\hypersetup{pdftitle={The minimum degree of minimally k-extendable graphs},
pdfsubject={Matching extension and factor-criticality},pdfkeywords={k-extendable graph, minimum degree, perfect matching, vertex cut}}
\renewcommand{\baselinestretch}{1.2}
\theoremstyle{definition}
\newtheorem{conjecture}{Conjecture}[section]
\newtheorem{theorem}{Theorem}[section]
\newtheorem{lemma}[theorem]{Lemma}
\newcommand{\sm}{\setminus}
\newcommand{\calC}{\mathcal{C}}
\newcommand{\arx}[1]{\href{https://arxiv.org/abs/#1}{\mbox{arXiv:#1}}}
\newcommand{\doiurl}[2]{\href{https://doi.org/#1}{#2}}
\setlist[enumerate]{label=\textup{(\roman*)},leftmargin=0pt,itemindent=0.38em,labelwidth=0pt,labelsep=0.38em,align=left,topsep=0pt,itemsep=0pt,parsep=0pt,partopsep=0pt}
\title{The minimum degree of minimally $k$-extendable graphs}
\author{Wuxian Chen\thanks{E-mail address: \href{mailto:wxchen26@163.com}{wxchen26@163.com}.}\\
  \small School of Mathematics and Statistics, Minnan Normal University, Zhangzhou, China}
\date{}
\begin{document}
\maketitle
\vspace{-4pt}

\begin{abstract}
\vspace{-4pt}
Lou and Yu [Discrete Appl. Math. 136 (2004), 55--61] conjectured that the minimum degree of a minimally $k$-extendable graph of order at most $4k$ belongs to $\{k+1,2k,2k+1\}$. We prove the nonbipartite case, which together with Lou's result for bipartite graphs settles the conjecture. For every $k\ge2$ and every even $n\ge4k+2$, we construct minimally $k$-extendable nonbipartite graphs of order $n$ with each minimum degree from $k+1$ to $2k+1$. 
We also prove that every minimally $k$-extendable graph $G$ of order $n\ge4k+2$ satisfies $\delta(G)\le\max\{2k+1,n/2+k-4\}$.
\end{abstract}


\section{Introduction}

All graphs are finite, simple and undirected. We follow Bondy and Murty~\cite{BM} for terminology and notation unless otherwise stated. A \emph{matching} is a set of pairwise nonadjacent edges. A vertex is \emph{covered} by a matching if it is incident with one of its edges. A matching is \emph{perfect} if it covers every vertex. A matching of size $k$ is called a \emph{$k$-matching}. For a positive integer $k$, a connected graph $G$ of order at least $2k+2$ is \emph{$k$-extendable} if it has a perfect matching and every $k$-matching of $G$ extends to a perfect matching. A $k$-extendable graph $G$ is \emph{minimally $k$-extendable} if $G-e$ fails to be $k$-extendable for every $e\in E(G)$. We write $\delta(G)$ and $\kappa(G)$ for the minimum degree and connectivity of $G$, respectively.

Plummer~\cite{Plummer} introduced $k$-extendable graphs. Ananchuen and Caccetta~\cite{AC} determined the possible values of the minimum degree for $k$-extendable graphs. We are concerned with the effect of edge minimality on these values. Lou~\cite{Lou} proved that every minimally $k$-extendable bipartite graph has at least $2k+2$ vertices of degree $k+1$. Lou and Yu~\cite[Theorem~7]{LY} proved that every nonbipartite $k$-extendable graph of order at most $4k$ is $2k$-connected. They proposed the following conjecture in 2004.

\begin{conjecture}[{Lou and Yu~\cite[Conjecture~1]{LY}}]\label{conj:LY}
Let $G$ be a minimally $k$-extendable graph of order $n$ with $n/2+1\le 2k+1$. Then $\delta(G)\in\{k+1,2k,2k+1\}$.
\end{conjecture}

The order condition in Conjecture~\ref{conj:LY} is equivalent to $n\le4k$. By the two results above, it suffices to show that $\delta(G)\le2k+1$ when $G$ is nonbipartite. The case $k=1$ follows from the result of He, Lu and Xue~\cite{HLX} on minimal matching covered graphs. Guo, Lu and Zhang~\cite{GLZ} proved that every minimally $2$-extendable claw-free graph has minimum degree $4$ or $5$, without any restriction on its order. Gan and Huang~\cite[Theorems~1.2 and~1.3]{GH} settled Conjecture~\ref{conj:LY} for $k=2$ and $k=3$.

Combining Lou's result with our analysis of the nonbipartite case gives the following refinement of Conjecture~\ref{conj:LY}.

\begin{theorem}\label{thm:main}
Let $G$ be a minimally $k$-extendable graph of order $n\le4k$.
\begin{enumerate}
\item \textup{(Lou~\cite{Lou})} If $G$ is bipartite, then $\delta(G)=k+1$.
\item If $G$ is nonbipartite and $n\le4k-2$, then $\delta(G)=2k+1$.
\item If $G$ is nonbipartite and $n=4k$, then $\delta(G)\in\{2k,2k+1\}$.
\end{enumerate}
\end{theorem}

Among nonbipartite graphs in Theorem~\ref{thm:main}, the minimum degree can equal $2k$ only at order $4k$. What happens at the next even order? Lou and Yu~\cite[Remark~1]{LY} gave a nonbipartite $k$-extendable graph of order $4k+2$ and connectivity $k+1$. To test the order restriction in Conjecture~\ref{conj:LY}, we also need edge minimality and control of the minimum degree. Our second theorem gives such constructions at all even orders beyond $4k$.

\begin{theorem}\label{thm:range}
Let $k\ge2$ and let $n\ge4k+2$ be even. For each integer $d$ with $k+1\le d\le2k+1$, there exists a minimally $k$-extendable nonbipartite graph $G$ of order $n$ with $\delta(G)=d$.
\end{theorem}

For $k\ge3$, the $k-2$ values $k+2,\ldots,2k-1$ are excluded by Theorem~\ref{thm:main}, and all occur at every even order starting with $4k+2$. Thus the order bound in the Lou--Yu conjecture is sharp for each $k\ge3$. Can the minimum degree exceed $2k+1$? Guo, Lu and Zhang~\cite[p.~2]{GLZ} recall the bound $n/2+k-1$ of Ananchuen and Caccetta for noncomplete minimally $k$-extendable graphs. We obtain the following bound for all orders beyond $4k$.

\begin{theorem}\label{thm:bound}
Let $G$ be a minimally $k$-extendable graph of order $n\ge4k+2$. Then $\delta(G)\le\max\{2k+1,n/2+k-4\}$.
\end{theorem}

Section~\ref{sec:prelim} collects the results used in the proofs. In Section~\ref{sec:proof}, the main difficulty is the case $n=4k$. We associate a forest with each inclusion-minimal component obtained by deleting a minimum vertex cut. Comparing the same matching obstruction at the two ends of a crossing edge gives a count involving three such forests. Section~\ref{sec:range} gives the constructions for Theorem~\ref{thm:range}. In Section~\ref{sec:bound}, we choose a largest set $Y$ for which $|Y|\ge2k$ and $G-Y$ has more than $|Y|-2k$ odd components. Its choice ensures that every component of $G-Y$ is factor-critical. We use alternating paths and minimum vertex cuts to exclude such a set under the degree assumption in the proof of Theorem~\ref{thm:bound}.

\section{Preliminaries}\label{sec:prelim}

For vertex-disjoint graphs $G$ and $H$, their union is denoted by $G\cup H$. We write $mH$ for the disjoint union of $m$ copies of $H$. Write $V(M)$ for the set of vertices covered by a matching $M$. Let $\alpha(H)$ be the independence number of $H$, let $\nu(H)$ denote the matching number of $H$, and let $o(H)$ denote its number of odd components. A nonneighbour of a vertex is always distinct from the vertex itself. We identify a component with its vertex set when taking intersections or counting vertices. We write $N_{G}(x)$ for the neighbourhood of $x$, $N(U)$ for the set of vertices outside $U$ with a neighbour in $U$, and $d_{U}(x)=|N_{G}(x)\cap U|$. For disjoint sets $U,W$, write $E(U,W)$ for the edges joining them. A $p$-cut is a set of $p$ vertices whose deletion disconnects the graph.

For a positive integer $p$, a graph $G$ of order at least $p+2$ is \emph{$p$-factor-critical} if $G-X$ has a perfect matching for every $p$-set $X\subseteq V(G)$. It is \emph{minimally $p$-factor-critical} if, in addition, $G-e$ fails to be $p$-factor-critical for every $e\in E(G)$. We use the term \emph{factor-critical} for a graph in which deleting any one vertex leaves a perfect matching, including the one-vertex graph.

We recall some bounds on connectivity, independence number and minimum degree.

\begin{lemma}[{Plummer~\cite{Plummer}, see also~\cite[Theorem~1.1]{ZLZ}}]\label{lem:plummer}
Every $k$-extendable graph is $(k+1)$-connected.
\end{lemma}

\begin{lemma}[{Maschlanka and Volkmann~\cite{MV}, see also~\cite[Theorem~1.5]{ZLZ}}]\label{lem:alpha}
If $G$ is a nonbipartite $k$-extendable graph of order $n$, then $\alpha(G)\le n/2-k$.
\end{lemma}

\begin{lemma}[{Lou and Yu~\cite[Theorem~7]{LY}}]\label{lem:ly}
Every nonbipartite $k$-extendable graph of order at most $4k$ is $2k$-connected.
\end{lemma}

\begin{lemma}[{Zhang, Wang and Lou~\cite{ZWL}, see also~\cite[Theorem~1.4]{ZLZ}}]\label{lem:zwl}
Every nonbipartite $k$-extendable graph of order at most $4k-2$ is $2k$-factor-critical.
\end{lemma}

\begin{lemma}[{Lu, Luo and Ma~\cite[Theorem~1.1]{LLM} and Zhao~\cite[Theorem~1.1]{Zhao}}]\label{lem:fc}
Every minimally $p$-factor-critical graph has minimum degree $p+1$.
\end{lemma}

Tutte's theorem detects the failure of a matching to extend after an edge is deleted. We also use the Gallai--Edmonds structure theorem and the Tutte--Berge formula.

\begin{lemma}[{Tutte~\cite{Tutte}}]\label{lem:tutte}
A graph $G$ has a perfect matching if and only if $o(G-X)\le |X|$ for every $X\subseteq V(G)$.
\end{lemma}

\begin{lemma}[{Gallai--Edmonds, see~\cite[Lemma~1.7]{ZLZ}}]\label{lem:ge}
Let $D$ be the set of vertices of a graph $G$ missed by at least one maximum matching of $G$, and let $R$ be the external neighbourhood of $D$ in $G$. Then every component of $G[D]$ is factor-critical. Every maximum matching of $G$ matches the vertices of $R$ into distinct components of $G[D]$ and leaves exactly one vertex uncovered in each component of $G[D]$ that receives no matching edge from $R$. All other vertices of $G$ are covered.
\end{lemma}

\begin{lemma}[{Tutte--Berge, see Bondy and Murty~\cite[Theorem~16.11]{BM}}]\label{lem:berge}
For every graph $G$, $|V(G)|-2\nu(G)=\max_{S\subseteq V(G)}\{o(G-S)-|S|\}$.
\end{lemma}

Let $G$ be $k$-extendable and $e\in E(G)$. We say that a $k$-matching $M$ of $G-e$ \emph{forces} $e$ if every perfect matching of $G$ containing $M$ also contains $e$. The next observation is useful in all three proofs.

\begin{lemma}\label{lem:forcing}
A $k$-extendable graph $G$ is minimally $k$-extendable if and only if every edge of $G$ is forced by some $k$-matching. If $G$ is minimally $k$-extendable and $2k$-factor-critical, then $\delta(G)=2k+1$.
\end{lemma}

\begin{proof}
For each $e\in E(G)$, the graph $G-e$ is connected by Lemma~\ref{lem:plummer}, and at least $k$ edges of any perfect matching of $G$ remain in $G-e$. Thus $G-e$ fails to be $k$-extendable precisely when some $k$-matching $M$ of $G-e$ does not extend to a perfect matching of $G-e$. Such a matching $M$ is precisely a matching forcing $e$. In this case $G-e-V(M)$ has no perfect matching. If $G$ is also $2k$-factor-critical and every edge is forced, it follows that $G$ is minimally $2k$-factor-critical. Apply Lemma~\ref{lem:fc}.
\end{proof}

Mader~\cite{Mader} proved that a cycle in a $k$-connected graph contains a vertex of degree $k$ if the deletion of any edge of the cycle destroys $k$-connectivity. We use the following form of the extension by Lu, Luo and Ma. In this criterion the selected components may have either parity.

\begin{lemma}[{Lu, Luo and Ma~\cite[(3.1), (3.2) and Lemmas~3.1, 3.4]{LLM}}]\label{lem:criterion}
Let $G$ be $(p+1)$-connected and let $G'$ be a subgraph of $G$ with $d_{G}(v)\ge p+2$ for all $v\in V(G')$. For each $e=xy\in E(G')$, suppose that there is a set $Y_{e}\subseteq V(G)\sm\{x,y\}$ of size $p+s_{e}$, with $s_{e}\ge0$, and a family $\calC_{e}$ of $s_{e}+2$ components of $G-e-Y_{e}$ satisfying the following conditions.
\begin{enumerate}
\item The vertices $x$ and $y$ belong to different members of $\calC_{e}$.
\item The union of any $j\ge1$ members of $\calC_{e}$ has at least $p+\min\{s_{e},j\}$ neighbours in $Y_{e}$.
\item If $e$ and $e'$ are distinct incident edges of $G'$ and $s_{e},s_{e'}>0$, then $|Y_{e}\cap Y_{e'}|\le p-1$.
\end{enumerate}
Then $G'$ is a forest. For any edge $e$ for which $G-e$ fails to be $(p+1)$-connected, one can choose $s_{e}=0$ in \textup{(i)} and \textup{(ii)}.
\end{lemma}

\section{Proofs of Theorem~\texorpdfstring{\ref{thm:main}}{1.1}(ii) and (iii)}\label{sec:proof}

\subsection{Reduction to the case of order \texorpdfstring{$4k$}{4k}}

Let $G$ be a minimally $k$-extendable nonbipartite graph of order $n\le4k$ and put $p=2k$. Then $\kappa(G)\ge p$ by Lemma~\ref{lem:ly}. For each $e\in E(G)$, fix a $k$-matching $M_{e}$ forcing $e$, as in Lemma~\ref{lem:forcing}. Thus $G-V(M_{e})$ has a perfect matching whereas $G-e-V(M_{e})$ has none.

If $G$ is $p$-factor-critical, Lemma~\ref{lem:forcing} gives $\delta(G)=p+1$. Lemma~\ref{lem:zwl} ensures that this argument applies whenever $n\le4k-2$, proving part~\textup{(ii)}. It also proves part~\textup{(iii)} when $G$ is $p$-factor-critical. Since $n$ is even and $\delta(G)\ge p$, it remains to exclude the following situation.

\medskip
\noindent\textbf{Standing assumptions.}
For the rest of this section, suppose for a contradiction that $G$ is minimally $k$-extendable and nonbipartite, $|V(G)|=2p=4k$, $\delta(G)\ge p+2$, and $G$ is not $p$-factor-critical. In particular, $p+2\le 2p-1$, so $k\ge2$. Call a $p$-set $Z$ \emph{exceptional} if $G-Z$ has no perfect matching.

\subsection{Exceptional sets and matching obstructions}
For $n=4k$ and $2k+1\le\delta(G)\le3k-1$, Zhang, Lou and Zhang~\cite[Theorem~2.1]{ZLZ} characterized the failure of $2k$-factor-criticality in a nonbipartite $k$-extendable graph by the existence of a partition into two equal parts, each inducing two factor-critical components of order at least three. We need this structure for \emph{every} exceptional set. To obtain it, we combine their argument with a vertex exchange.

\begin{lemma}\label{lem:halves}
For every exceptional set $Z$, each of $G[Z]$ and $G-Z$ consists of exactly two factor-critical components. Moreover, $\kappa(G)=p$, and $o(G-Y)\le |Y|-p$ for every $Y\subseteq V(G)$ with $|Y|>p$.
\end{lemma}

\begin{proof}
Partition $V(G)$ into two $p$-sets $A$ and $B$. Every perfect matching of $G$ uses equally many edges inside $A$ and inside $B$, since its crossing edges cover equally many vertices on the two sides. By $k$-extendability, $G[A]$ has a perfect matching if and only if $G[B]$ does. Suppose that $\nu(G[A])=k-1$. As $\delta(G)>p$, there is an edge in $G[B]$. Extend this edge together with a maximum matching of $G[A]$ to a perfect matching of $G$. Its restriction to $B$ has $k-1$ edges, so $\nu(G[B])=k-1$ as well.

Apply Lemma~\ref{lem:ge} to both sides. For $I\in\{A,B\}$, let $D_{I}$ be the vertices missed by some maximum matching of $G[I]$, put $R_{I}=N(D_{I})\cap I$ and let $C_{I}=I\sm(D_{I}\cup R_{I})$. If $x\in D_{A}$ and $xy$ is an edge with $y\in B$, extend $xy$ together with a maximum matching of $G[A]$ missing $x$. The restriction to $B$ is a maximum matching missing $y$, so $y\in D_{B}$. By symmetry, a crossing edge has either both ends in $D_{A}\cup D_{B}$ or neither.

Every edge of $G[I]$ belongs to a maximum matching of $G[I]$, as one sees by extending it together with a maximum matching on the other side. By Lemma~\ref{lem:ge}, every maximum matching of $G[I]$ matches all vertices of $R_{I}$ into $D_{I}$. Consequently $R_{I}$ is independent and $|R_{I}|\le k-1$. Thus $|R_{A}|+|R_{B}|\le 2k-2<p$. As there are no edges between $D_{A}\cup D_{B}$ and $C_{A}\cup C_{B}$, the $p$-connectivity of $G$ implies that $C_{A}=C_{B}=\varnothing$.

If either $R$-set is nonempty, assume $|R_{A}|\ge |R_{B}|$ and choose $u\in R_{A}$. All its neighbours lie in $D_{A}\cup R_{B}$, so $d_{G}(u)\le p-|R_{A}|+|R_{B}|\le p$, a contradiction. Hence $D_{A}=A$ and $D_{B}=B$. Lemma~\ref{lem:ge} now gives factor-critical components on each side, with one vertex missed in each component by a maximum matching. Each side has exactly $p-2(k-1)=2$ such components.

It remains to rule out a $p$-set of matching number less than $k-1$. Starting with such a set, exchange one vertex at a time until reaching the ends of a $k$-matching. Each exchange changes the matching number by at most one. At the first step reaching $k-1$, every vertex of the new set belongs to its Gallai--Edmonds set $D$. In particular, a maximum matching misses the newly inserted vertex. All its edges were already present in the previous set, a contradiction.

For every exceptional $Z$, neither side of the partition $(Z,V(G)\sm Z)$ has a perfect matching, so both sides have matching number $k-1$. Thus $Z$ is a $p$-cut. Such a set exists by our standing assumptions, so $\kappa(G)=p$. Given $|Y|>p$, take a $p$-set $Z\subset Y$. If $G-Z$ has a perfect matching, deleting $|Y|-p$ further vertices leaves at most $|Y|-p$ odd components. Otherwise $G-Z$ has two factor-critical components. An untouched component contributes one odd component, and deleting $j\ge1$ vertices from either component leaves at most $j-1$ odd components, since deleting the first vertex leaves a perfect matching. Since at least one of the two components is hit, the sum is at most $|Y|-p$.
\end{proof}

For every $e=xy\in E(G)$, fix a set $X_{e}$ of minimum cardinality subject to both of the following requirements.
\begin{enumerate}
\item $|X_{e}|\ge p$ and $X_{e}$ is not itself an exceptional $p$-set.
\item $o(G-e-X_{e})>|X_{e}|-p$.
\end{enumerate}
Apply Lemma~\ref{lem:tutte} to $G-e-V(M_{e})$. It gives a set $S$ with $o(G-e-V(M_{e})-S)>|S|$. Hence $V(M_{e})\cup S$ satisfies both conditions, even when $S=\varnothing$, since $G-V(M_{e})$ has a perfect matching. We minimize over \emph{all} sets satisfying the two conditions and use the same $X_{e}$ at both ends of $e$.

Put $X=X_{e}$ and $r=|X|-p$. If $r>0$, Lemma~\ref{lem:halves} gives $o(G-X)\le r$. For $r=0$ this follows from the definition of $X$. The number of odd components has the parity of the order, and removing an edge increases this number by at most two. Thus $o(G-X)=r$ and $o(G-e-X)=r+2$. In particular $x,y\notin X$, and $x$ and $y$ lie in distinct odd components of $G-e-X$.

For $v\in\{x,y\}$ let $D_{e}(v)$ be the component of $G-e-X_{e}$ containing $v$, and put $w_{e}(v)=|D_{e}(v)|+r$. The only edge of $G-X_{e}$ leaving $D_{e}(v)$ is $e$. Thus $p+2\le d_{G}(v)\le |X_{e}|+|D_{e}(v)|$, so $w_{e}(v)\ge2$. Also $w_{e}(x)+w_{e}(y)\le p$. Indeed, of the $p-r$ vertices outside $X_{e}$, at least $r$ belong to the other $r$ odd components. Any even components can only decrease the sum.

\subsection{Forests associated with minimum cuts}
Let $\mathcal{U}$ be the family of all vertex sets of components of $G-T$ as $T$ ranges over the $p$-cuts of $G$. Fix an inclusion-minimal member $U$ of $\mathcal{U}$. Put $T=N(U)$, $P=V(G)\sm T$ and $O=P\sm U$. When necessary, we write $T_{U},P_{U},O_{U}$ for these sets. Since $G$ is $p$-connected, $T$ is the $p$-cut giving rise to $U$, and every component of $G-T$ has neighbourhood $T$. There are no edges between $U$ and $O$. Let $H_{U}$ be obtained from $G[U\cup T]$ by adding all missing edges in $T$.

\begin{lemma}\label{lem:clique}
The graph $H_{U}$ is $(p+1)$-connected. If $Z\subseteq U\cup T$ is exceptional, then $Z=T$.
\end{lemma}

\begin{proof}
For every nonempty proper subset $W$ of $U$ we have $|N(W)|\ge p+1$. Indeed, $N(W)$ separates $W$ from $O$, and equality $|N(W)|=p$ would give a member of $\mathcal U$ properly contained in $U$. Since $\delta(G)\ge p+2$, we also have $|U|\ge3$. If deleting at most $p$ vertices disconnects $H_{U}$, the deleted set cannot be $T$, since $G[U]$ is connected. As the surviving vertices of $T$ form a nonempty clique, some component lies entirely in $U$. Its external neighbourhood in $G$ lies in the deleted set. Thus the component must be $U$, forcing the deleted set to be $T$, a contradiction.

Suppose $Z\ne T$ is exceptional and contained in $U\cup T$. All vertices of $O$ lie in one component of $G-Z$ together with $T\sm Z$, since every component of $G[O]$ has neighbourhood $T$. By Lemma~\ref{lem:halves}, the other component is contained in $U\sm Z$. Since $Z\cap U\ne\varnothing$, this contradicts the choice of $U$.
\end{proof}

Consider the edges of $G[U]$ and the edges $xy$ with $x\in U$, $y\in T$ and $d_{U}(y)\ge3$. Call these edges \emph{eligible for $U$}. Both ends of every such edge have degree at least $p+2$ in $H=H_{U}$. Indeed, $d_{H}(x)=d_{G}(x)$ for $x\in U$, and $d_{H}(y)=p-1+d_{U}(y)$ for $y\in T$.

Condition~\textup{(i)} in the choice of $X_{e}$ permits $X_{e}$ to contain an exceptional $p$-set when $|X_{e}|>p$. The next definition imposes a stronger requirement in its second case. Let $H'_{U}$ consist of the eligible edges $e$ satisfying either of the following two conditions, together with their ends.
\begin{enumerate}
\item $H-e$ is not $(p+1)$-connected.
\item $H-e$ is $(p+1)$-connected, $X_{e}\subseteq U\cup T$, and $X_{e}$ contains no exceptional $p$-set.
\end{enumerate}

\begin{lemma}\label{lem:forest}
For every inclusion-minimal $U\in\mathcal U$, the graph $H'_{U}$ is a forest.
\end{lemma}

\begin{proof}
For edges of type~\textup{(i)}, use Lemma~\ref{lem:criterion} with $s_{e}=0$. For an edge $e$ of type~\textup{(ii)}, put $Y_{e}=X=X_{e}$ and $s_{e}=r=|X|-p$. We show that the $r+2$ odd components of $G-e-X$ give the required family of components in $H-e-X$.

If $T\subseteq X$, then $G-T$ has a perfect matching, since $X$ contains no exceptional set. Hence every component in $O$ has even order. The edge $e$ has both ends in $U$, so all the odd components under consideration are unchanged in $H-e-X$.

If $T\sm X\ne\varnothing$, all vertices of $O$ and $T\sm X$ belong to a single component of $G-e-X$. This uses $X\cap O=\varnothing$ and the fact that $e$ has an end in $U$. Deleting $O$ and making $T\sm X$ a clique preserves the connectivity of the remaining part of this component and merges no two components. If $z\in X$ has a neighbour in $O$, then $z\in T$ and hence $z$ is adjacent in $H-e$ to all of $T\sm X$. Thus intersecting the chosen components with $U\cup T$ preserves their distinctness, the locations of the ends of $e$, and all their neighbours in $X$. The resulting components need not be odd, which Lemma~\ref{lem:criterion} permits.

In particular $r>0$, since otherwise $X$ would disconnect $H-e$. If the union of $j$ chosen odd components in the original graph had fewer than $p+\min\{r,j\}$ neighbours in $X$, choose $X'\subseteq X$ of size $p+\min\{r,j\}-1$ containing all these neighbours. These $j$ components persist in $G-e-X'$, so $o(G-e-X')\ge j>|X'|-p$. Since $X'$ contains no exceptional set, this contradicts the minimality of $|X|$. The same neighbourhood bound therefore holds in $H$.

Finally, if two distinct incident edges $e,e'$ of type~\textup{(ii)} satisfy $|X_{e}\cap X_{e'}|\ge p$, take a $p$-set $Z$ in their intersection. Then $G-Z$ has a perfect matching. Every such matching must use $e$, since otherwise deleting the $r$ vertices of $X_{e}\sm Z$ from $G-e-Z$ would leave at most $r$ odd components. The same argument forces $e'$, which is impossible. All hypotheses of Lemma~\ref{lem:criterion} are satisfied.
\end{proof}

\subsection{Edges outside the forest}

We adapt the comparison of components in the proof of~\cite[Lemma~4.2]{LLM}. We need only a lower bound on $w_{e}(x)$, valid even when $|U|>p/2$.

\begin{lemma}\label{lem:outside}
Let $e=xy$ be eligible for $U$, with $x\in U$ and $e\notin E(H'_{U})$. If $X_{e}\cap O=\varnothing$, then $T$ is exceptional, $T\subseteq X_{e}$ and $y\in U$. Otherwise $w_{e}(x)\ge p-|U|+2$.
\end{lemma}

\begin{proof}
Write $X=X_{e}$, $r=|X|-p$ and $D=D_{e}(x)$. Since $e\notin E(H'_{U})$, the graph $H_{U}-e$ is $(p+1)$-connected. If $X\cap O=\varnothing$, then $X\subseteq U\cup T$ and $X$ must contain an exceptional set by the definition of $H'_{U}$. This set is $T$ by Lemma~\ref{lem:clique}. Since $y\notin X$, we have $y\in U$.

Suppose $b=|X\cap O|>0$. Put $a=|X\cap U|$ and $d=|T\sm X|$, so $a+b=d+r$. We have $a>0$. Indeed, if $a=0$ and $y\in U$, then $G[U]-e=(H_{U}-e)-T$ connects $x$ to $y$. If $a=0$ and $y\in T$, then $G[U]$ is intact and $y$ has a neighbour in $U$ other than $x$. Both cases contradict $D_{e}(x)\ne D_{e}(y)$.

For each component of $G-e-X$ with vertex set $Q$, write $t(Q)=|T\cap Q|$. We use two estimates.
\begin{enumerate}
\item If $Q$ meets $U$, then $t(Q)\ge d-a+1$. In $H_{U}-e$, the set $(X\cap U)\cup(X\cap T)\cup(Q\cap T)$ separates $Q\cap U$ from an end of $e$ outside $Q$. Thus $a+p-d+t(Q)\ge p+1$.
\item If $Q$ meets $O$, then $t(Q)\ge d-b$. In $G$, the set $(X\cap O)\cup(X\cap T)\cup(Q\cap T)$ separates $Q\cap O$ from $U$, since $e$ has no end in $O$. Thus $b+p-d+t(Q)\ge p$.
\end{enumerate}

We claim that $O\sm X\subseteq D$. This holds trivially if $O\subseteq X$. Suppose to the contrary that some component meeting $O$ has vertex set $Q'\ne D$. Among the $r+2$ odd components, let $m$ lie entirely in $U$, let $h$ lie entirely in $O$, and let $q$ meet $T$. These classes are exhaustive since there are no edges between $U$ and $O$. Thus $m+h+q=r+2$ and $q\le d$.

At least $q-1$ odd components meeting $T$ lie outside $D$, and the same bound holds outside $Q'$, even if $|Q'|$ is even. Hence $q-1\le d-t(D)\le a-1$ and $q-1\le d-t(Q')\le b$. Counting outside both $D$ and $Q'$ gives $q-2\le d-t(D)-t(Q')\le a+b-d-1=r-1$. Hence $m+h=r+2-q\ge1$.

If $m>0$, estimate~\textup{(i)} gives $a\ge d+1$. Restoring $X\cap O$ leaves the $m$ components intact in $G-e-(X\sm O)$. Since $p<|X\sm O|=p+a-d<|X|$, minimality of $|X|$ gives $m\le a-d$.

If $h>0$, estimate~\textup{(ii)} gives $b\ge d$. For $b>d$, restoring $X\cap U$ similarly gives $h\le b-d$, since $a>0$. For $b=d$, the set $Y=X\sm U$ has size $p$. Neither the vertices restored in $U$ nor the edge $e$ meet or join any of the $h$ odd components in $O$, so they persist in $G-Y$. Thus $Y$ is exceptional. By Lemma~\ref{lem:halves}, $G-Y$ has just two components, one containing $U$, so $h\le1$. In either case $h\le b+1-d$.

Consequently, $a-m$ is at least $d$ if $m>0$ and at least $q$ otherwise. Likewise $b+1-h$ is at least $d$ if $h>0$ and at least $q$ otherwise. Since $m+h\ge1$ and $d\ge q$, their sum is at least $d+q$. Yet $(a-m)+(b+1-h)=d+r+1-(r+2-q)=d+q-1$. This contradiction proves the claim.

Now $D$ contains $x$, all $|O|-b$ vertices of $O\sm X$, and at least $d-a+1=b-r+1$ vertices of $T$ by~\textup{(i)}. Hence $w_{e}(x)=|D|+r\ge |O|+2=p-|U|+2$.
\end{proof}

\subsection{Covering the crossing edges}

Choose $F\in\mathcal U$ of minimum order over the whole family and put $f=|F|$ and $T=T_{F}$. Since $G-T$ has order $p$ and at least two components, $f\le p/2$. Each vertex of $F$ has at most $p$ neighbours outside $F$, so $\delta(G[F])\ge2$ and $f\ge3$.

\begin{lemma}\label{lem:split}
The set $T$ is exceptional and $f>3$.
\end{lemma}

\begin{proof}
By Lemma~\ref{lem:forest}, some edge $e=xy$ of a cycle in $G[F]$ lies outside $H'_{F}$. If $X_{e}$ meets $O_{F}$, applying Lemma~\ref{lem:outside} at both ends gives $p\ge w_{e}(x)+w_{e}(y)\ge2(p-f+2)\ge p+4$. Thus $X_{e}$ misses $O_{F}$ and $T$ is exceptional.

If $f=3$, every vertex of $F$ has at most two neighbours in $F$ and hence is adjacent to all of $T$. Since $H'_{F}$ is a forest, some edge $e=xy$ of this $K_{3,p}$, with $x\in F$, lies outside $H'_{F}$. It is eligible for $F$. As $y\in T$, Lemma~\ref{lem:outside} gives $w_{e}(x)\ge p-1$, contradicting $w_{e}(y)\ge2$ and $w_{e}(x)+w_{e}(y)\le p$.
\end{proof}

By Lemmas~\ref{lem:halves} and~\ref{lem:split}, $G[T]$ has two components with vertex sets $C_{1}$ and $C_{2}$. Each of these sets belongs to $\mathcal U$, since deleting the $p$ vertices outside $T$ leaves $G[T]$. For each $i\in\{1,2\}$ choose an inclusion-minimal member $L_{i}$ of $\mathcal U$ contained in $C_{i}$. By disjointness and the choice of $F$, we have $f\le |L_{i}|\le p-f$. Each $x\in F$ misses at most $p+(f-1)-(p+2)=f-3$ vertices of $T$. Hence $d_{L_{i}}(x)\ge |L_{i}|-f+3\ge3$ and $F\subseteq T_{L_{i}}$.

\begin{lemma}\label{lem:cover}
For $i\in\{1,2\}$, every edge $e=xy$ with $x\in F$, $y\in L_{i}$ and $d_{F}(y)\ge3$ belongs to $H'_{F}$ or $H'_{L_{i}}$.
\end{lemma}

\begin{proof}
The edge $e$ is an eligible crossing edge for both $F$ and $L_{i}$. If it belongs to neither forest, Lemma~\ref{lem:outside} gives $w_{e}(x)\ge p-f+2$ and $w_{e}(y)\ge p-|L_{i}|+2$. Both bounds refer to the same $X_{e}$. Hence $p\ge w_{e}(x)+w_{e}(y)\ge 2p-f-|L_{i}|+4\ge p+4$, a contradiction.
\end{proof}

\begin{proof}[Completion of the proof of Theorem~\ref{thm:main}]
Put $W=L_{1}\cup L_{2}$ and $W^{+}=\{y\in W:d_{F}(y)\ge3\}$. Since $|W|\ge2f$ and each vertex of $F$ misses at most $f-3$ vertices of $W$, we have $\sum_{y\in W}(d_{F}(y)-2)\ge(f-2)|W|-f(f-3)\ge f(f-1)$.

Deleting nonpositive summands can only increase this sum. By Lemma~\ref{lem:cover}, the edges from $F$ to $W^{+}$ are covered by three forests. The forest $H'_{F}$ contributes at most $f+|W^{+}|-1$ such edges, and for each $i$ we count only the edges of $H'_{L_{i}}$ from $F$ to $L_{i}\cap W^{+}$. There are at most $f+|L_{i}\cap W^{+}|-1$ of these. Thus $\sum_{y\in W^{+}}(d_{F}(y)-2)=|E(F,W^{+})|-2|W^{+}|\le3(f-1)$.

It follows that $f(f-1)\le3(f-1)$, contrary to Lemma~\ref{lem:split}. This proves part~\textup{(iii)}.
\end{proof}

\section{Proof of Theorem~\texorpdfstring{\ref{thm:range}}{1.2}}\label{sec:range}

Put $h=d-k$, so $1\le h\le k+1$. For $k\ge3$ we construct $G$ with an independent set $S$ of size $k+1$ such that $G-S$ consists of a complete graph of order $h$ and a regular graph. Joining the clique to all of $S$ gives each of its vertices degree $d$. We first choose the regular graph.

\begin{lemma}\label{lem:range-regular}
Let $k\ge3$, $r\in\{k,k+1\}$ and $b\ge2k$, where $b\equiv r-1\pmod{2}$. There is an $r$-regular $(r-1)$-factor-critical graph $H$ of order $b$. If $r=k+1$, we may choose $H$ so that it admits a proper $r$-colouring and the neighbours of each vertex induce a subgraph containing two disjoint edges.
\end{lemma}

\begin{proof}
For $r\ge4$, take the Harary graph $H_{r,b}$~\cite{Harary}. Arrange the vertices $0,1,\ldots,b-1$ in cyclic order and join each vertex to the first $t=\lfloor r/2\rfloor$ vertices in each direction. If $r$ is odd, then $b$ is even, and we also join each vertex to its antipode. The graph is $r$-regular and, by Zhang, Zhang, Lou and Wen~\cite[Theorems~2.1 and~2.2]{ZZLW}, it is $(r-1)$-factor-critical.

If $r=k+1$, the two nearest neighbours in each direction are adjacent, giving two disjoint edges in the neighbourhood of each vertex. Here $b\ge2k>r+1$ and $H_{r,b}$ is connected and $r$-regular with $r\ge4$. It is therefore neither complete nor an odd cycle, so it admits a proper $r$-colouring by Brooks' theorem~\cite{Brooks}.

It remains to consider $r=k=3$. Write $b=2m$. If $m$ is even, the Harary graph $H_{3,2m}$, obtained by joining antipodal vertices of a cycle of order $2m$, is $2$-factor-critical by~\cite[Theorem~2.3]{ZZLW}. If $m$ is odd, take the $m$-prism (see~\cite[Section~1.4.5]{LCKM}), obtained from two disjoint cycles of order $m$ by joining corresponding vertices by a perfect matching. Deleting one vertex from each cycle leaves two paths of even order. If both lie on one cycle, exactly one of the remaining paths on that cycle has odd order. Match an end of this path to the corresponding vertex on the other cycle. All remaining paths have even order.
\end{proof}

\subsection{The construction for \texorpdfstring{$k\ge3$}{k at least 3}}

Let $H_{1}$ be a complete graph of order $h$. Put $b=n-k-1-h$ and let $r=k$ if $h$ is even and $r=k+1$ if $h$ is odd. Since $b\ge2k$ and $b\equiv r-1\pmod{2}$, we may take an $r$-regular graph $H_{2}$ of order $b$ as in Lemma~\ref{lem:range-regular}. Let $H$ be the disjoint union of $H_{1}$ and $H_{2}$. Add an independent set $S$ of $k+1$ vertices and join every vertex of $H_{1}$ to every vertex of $S$. If $h$ is even, join every vertex of $H_{2}$ to every vertex of $S$. If $h$ is odd, take a proper $(k+1)$-colouring $f:V(H_{2})\to S$ and join each $x\in V(H_{2})$ to every vertex of $S\sm\{f(x)\}$.

The resulting graph $G$ is connected. It contains a triangle since the ends of any edge of $H_{2}$ have a common neighbour in $S$. The degrees of the vertices in $H_{1}$ and $H_{2}$ are $k+h$ and $2k+1$, respectively. When $h$ is odd, each colour class has size at most $b/2$, by counting the edges from the class to its complement in the regular graph $H_{2}$. Thus each vertex of $S$ has degree at least $h+b/2\ge h+k$, giving $\delta(G)=d$.

We use the following consequence of Hall's theorem~\cite{Hall}. Let $U\subseteq V(H)$ and $L\subseteq S$ with $|U|=|L|\ge1$. Every nonempty proper subset of $U$ has at least $|L|-1$ neighbours in $L$. Thus $U$ can be matched to $L$ if and only if every vertex of $L$ has a neighbour in $U$. This holds whenever $h$ is even, $U$ meets $V(H_{1})$, or $U$ contains two vertices of $H_{2}$ of different colours.

\subsection{Extendability and minimality}

Let $M$ be a $k$-matching of $G$ with $t$ edges in $H$. Put $D=V(M)\cap V(H)$, $D_{i}=D\cap V(H_{i})$ for $i\in\{1,2\}$, and $L=S\sm V(M)$. Then $|D|=k+t$ and $|L|=t+1$. Let $j=|D_{2}|$ and let $q$ be the number of vertices missed by a maximum matching of $H-D$.

We show that $q\le t+1$. Since $H_{1}$ is complete, at most one vertex of $H_{1}-D_{1}$ is uncovered. If $j\ge r-1$, first delete $r-1$ vertices of $D_{2}$ from $H_{2}$ and take a perfect matching. Each remaining deletion uncovers at most one more vertex, so $q\le1+(j-r+1)\le t+2$. If $j<r-1$, then $H_{2}-D_{2}$ has a perfect matching or is factor-critical according as $b-j$ is even or odd, giving $q\le2$. Indeed, if deleting any $i$ vertices of $H_{2}$ leaves a perfect matching, where $2\le i\le r-1$, then so does deleting any $i-2$. After these deletions an edge remains, since $b\ge i+2$ and two further deletions leave a perfect matching. Delete its ends and add it back to the resulting perfect matching. Iterating down to $j$ or $j+1$ deletions gives the assertion. In either case $q\le t+2$. As $|V(H-D)|=n-2k-1-t$, we have $q\equiv t+1\pmod{2}$, proving the claim.

Since $|V(H-D)|\ge t+1$, discard $(t+1-q)/2$ edges of a maximum matching of $H-D$. The $t+1$ uncovered vertices can be matched to $L$ by the preceding application of Hall's theorem if $h$ is even, if $H_{1}-D_{1}$ has odd order, or if an edge was discarded. Indeed, in the last case its ends lie in $H_{1}$ or have different colours in $H_{2}$ when $h$ is odd.

It remains to consider $h$ odd, $|V(H_{1}-D_{1})|$ even and $q=t+1$. Now $r=k+1$ and $j\le k+t-1$ since $|D_{1}|$ is odd. All uncovered vertices lie in $H_{2}$. If $j\ge k$, the deletion argument gives $q\le j-k\le t-1$, a contradiction. Thus $j<k$, so $q\le1$ and $q=t+1=1$. Consequently $H_{2}-D_{2}$ is factor-critical and has at least $2k-(k-1)=k+1$ vertices, so it contains an edge. Its ends have different colours, so at least one is adjacent to the unique vertex of $L$. Leave that end uncovered and match it to $L$. This proves $k$-extendability.

To prove minimality, we give a $k$-matching forcing each edge $e$. In \textup{(i)} and \textup{(ii)}, match the indicated $k$-set $D\subseteq V(H)$ greedily into $S$, using $d_{S}(v)\ge k$ for every $v\in V(H)$. The remaining vertex of $S$ must be matched into $H_{i}-D_{i}$ for the unique $i$ such that $|V(H_{i}-D_{i})|$ is odd.
\begin{enumerate}
\item If $e=xy\in E(H_{1})$, take all vertices of $H_{1}$ except $x,y$ and complete $D$ with vertices of $H_{2}$. Only $x,y$ remain in $H_{1}$, so they must be matched to each other.
\item If $e=xy\in E(H_{2})$, take $N_{H_{2}}(x)\sm\{y\}$ and, if $h$ is even, one vertex of $H_{1}$. Then $|D|=k$ and the remaining part of $H_{1}$ has odd order. The only available neighbour of $x$ in $H_{2}$ is $y$, forcing $xy$.
\item If $e=sx$ with $s\in S$ and $x\in V(H_{1})$, take all vertices of $H_{1}$ except $x$ and complete $D$ with vertices of $H_{2}$. When $h=1$, include both ends of an edge of $H_{2}$ so that $D$ contains two colours. By the observation above, $D$ can be matched to $S\sm\{s\}$, leaving $s$ as the only available neighbour of $x$.
\item Suppose $e=sx$ with $s\in S$ and $x\in V(H_{2})$. If $h$ is even, match $N_{H_{2}}(x)$ to $S\sm\{s\}$. If $h$ is odd, choose disjoint edges $uv,wz$ in the subgraph induced by $N_{H_{2}}(x)$. Take $uv$ and match the $k-1$ vertices of $N_{H_{2}}(x)\sm\{u,v\}$ to $S\sm\{s,f(x)\}$. This is possible since $s\ne f(x)$ and $f(w)\ne f(z)$. All neighbours of $x$ except $s$ are then covered, so $sx$ is forced.
\end{enumerate}
Thus $G$ is minimally $k$-extendable by Lemma~\ref{lem:forcing}. In fact $\kappa(G)=k+1$ in this construction, since $S$ is a vertex cut and Lemma~\ref{lem:plummer} applies.

\subsection{The case \texorpdfstring{$k=2$}{k=2}}

Join every vertex of an independent set $S$ of size three to every vertex of a graph $H$ of order $n-3$. Suppose that deleting any two vertices of $H$ leaves a matching missing just one vertex. Every $2$-matching with $t$ edges in $H$ covers $2+t$ vertices of $H$. Delete two of them first and then the other $t$. The remaining graph has a matching missing at most $1+t$ vertices. By parity and $n-5-t\ge1+t$, we can discard edges to leave exactly $1+t$ vertices uncovered and match them to the remaining vertices of $S$. Hence the resulting graph is $2$-extendable.

For $d=4$, let $H$ be the disjoint union of a copy of $K_{2}$ and an odd cycle of order $n-5$. For $d=5$, take an odd cycle of order $n-3$. On an odd cycle, deleting zero, one or two vertices leaves a matching missing one, zero or one vertex, respectively. In the last case exactly one of the remaining paths has odd order. This proves the deletion condition for both choices, including deletions meeting the $K_{2}$ component. Both joins contain triangles. The vertices of $S$ have degree $n-3$, and every vertex of $H$ gains three neighbours, giving the stated minimum degrees. To force $sx$ with $s\in S$ and $x\in V(H)$, choose two vertices of $H$ distinct from $x$ that together include all its neighbours in $H$, and match them to $S\sm\{s\}$. To force a cycle edge $xy$, match the other neighbours of $x$ and $y$ on the cycle to two vertices of $S$. These neighbours are distinct since the cycle has length at least five. This leaves $xy$ as a component of order two in the remaining part of $H$. The other components have odd total order, so the last vertex of $S$ must be matched into one of them. The same argument forces the edge of the $K_{2}$ component in the first construction by matching any two cycle vertices into $S$.

For $d=3$, take $H$ to be the disjoint union of an isolated vertex $x$ and a complete graph of order $n-4$. After two deletions, either $x$ remains with a complete graph of even order or only a complete graph of odd order remains. Thus the deletion condition holds. Starting from the resulting join, delete edges one at a time while preserving $2$-extendability until the graph is minimally $2$-extendable. By Lemma~\ref{lem:plummer}, the minimum degree stays at least three, so $x$ retains all three neighbours. The graph remains nonbipartite throughout. Indeed, at the first step producing a bipartite graph, its two parts would have equal size since it has a perfect matching. The edge just deleted would have both ends in one part and hence could not have belonged to any perfect matching before deletion. This is impossible, since before deletion the edge was disjoint from at least one edge of a perfect matching, and the resulting $2$-matching extended to a perfect matching. This completes the proof of Theorem~\ref{thm:range}.\qed

\section{Proof of Theorem~\texorpdfstring{\ref{thm:bound}}{1.3}}\label{sec:bound}

The case $k=1$ follows from the theorem of He, Lu and Xue~\cite{HLX} on minimal matching covered graphs. Let $k\ge2$, and let $G$ be a minimally $k$-extendable graph of order $n\ge4k+2$. Put $p=2k$, $\ell=n/2-k$ and $L=\max\{5,\ell\}$. Thus $n=p+2\ell$ and $\ell\ge k+1$. Suppose, to the contrary, that $\delta(G)\ge p+L-3$. By Lou's theorem~\cite{Lou}, $G$ is nonbipartite. Hence $\alpha(G)\le\ell$ by Lemma~\ref{lem:alpha}. Since $\delta(G)\ge p+2$, Lemma~\ref{lem:forcing} implies that $G$ is not $p$-factor-critical.

\subsection{Components left by a minimum vertex cut}\label{subsec:cut}

For each edge $e=xy$, take a $k$-matching $M$ forcing $e$ and apply Lemma~\ref{lem:tutte} to $G-e-V(M)$. There is a set $X\supseteq V(M)$ such that $o(G-e-X)>r=|X|-p$. Since $G-V(M)$ has a perfect matching, $o(G-X)\le r$. By parity, deleting $e$ must increase the number of odd components by two, giving $o(G-X)=r$ and $o(G-e-X)=r+2$. In particular, $2\ell-r\ge r+2$, so $0\le r\le\ell-1$. The edge $e$ is a cut edge of an even component of $G-X$. Write $D_{x}$ and $D_{y}$ for the vertex sets of the two odd components into which it splits, with $x\in D_{x}$ and $y\in D_{y}$. Every common neighbour of $x$ and $y$ belongs to $X$.

\begin{lemma}\label{lem:cutbound}
We have $\kappa(G)\ge p$. Moreover, if a $p$-set $T$ is such that $G-T$ consists of two factor-critical components, then both components have order $\ell$, where $\ell\ge5$ is odd.
\end{lemma}

\begin{proof}
Suppose first that $\kappa(G)<p$, and choose a minimum vertex cut $T$. For the second assertion, suppose that $\kappa(G)\ge p$ and take $T$ as in that assertion, so again $T$ is a minimum vertex cut. In either case let $c=p-|T|$. If $c=0$, we have the additional hypothesis that both components of $G-T$ are factor-critical.

Let $F$ be the vertex set of a smallest component of $G-T$, and set $W=V(G)\sm(F\cup T)$. Every vertex of $T$ has a neighbour in each component of $G-T$. The minimum degree bound gives $L+c-2\le |F|$, and $|F|\le\ell+c/2$ since $G-T$ has order $2\ell+c$. Write $|F|=L+c-2+g$. Then $0\le g\le2$, and every vertex of $F$ has at most $g$ nonneighbours in $F\cup T$, excluding itself. If $g=2$, the two bounds force $c=0$ and $|F|=|W|=\ell=L$. Since $G[F]$ is factor-critical, $\ell$ is odd. It suffices to exclude $g=0,1$.

For an edge $e$ with an end in $F$, take $X$ as above, and put $b=|W\cap X|$ and $d=|T\sm X|$. If $D$ is the vertex set of a component of $G-e-X$ meeting $W$, then $|D\cap T|\ge d-b$. Indeed, all neighbours of $D\cap W$ outside this set lie in $(X\cap W)\cup(X\cap T)\cup(D\cap T)$. These vertices separate $D\cap W$ from $F$ in $G$, so $b+|T|-d+|D\cap T|\ge |T|$.

\medskip
\noindent\textbf{Case 1.} $g=0$.

Take $e=xy$ with $x\in F$ and $y\in T$. Every vertex in $F\sm\{x\}$ is a common neighbour of $x$ and $y$, so $F\sm\{x\}\subseteq X$. Also $T\sm(X\cup\{y\})\subseteq D_{x}$. Thus $r=L-3+b-d$. If $r=0$, then $D_{y}$ meets $W$, since otherwise $D_{y}=\{y\}$ and $d_{G}(y)\le p+1$. The preceding estimate gives $b\ge d-1$, so $r\ge L-4>0$, a contradiction.

Hence $r>0$. The $r$ odd components other than those containing $x$ and $y$ lie entirely in $W$. Thus $b\ge d\ge1$ and $r\ge L-3$. Each of these components has at least $\delta(G)+1-b-|T|+d\ge2L+c-5-r$ vertices. Consequently $r(2L+c-5-r)\le |W|-b\le L+2-b$. When $c=0$, the graph $G[W]$ is factor-critical. Deleting the first vertex of $W\cap X$ leaves a perfect matching, so $r\le o(G[W\sm X])\le b-1$. Thus in both cases $r(2L-4-r)\le L+2$. If $L=5$, then $2\le r\le4$ and the left side is at least eight. If $L\ge6$, then $L-3\le r\le L-1$ and the left side is at least $(L-3)^{2}>L+2$. Both are impossible.

\medskip
\noindent\textbf{Case 2.} $g=1$.

Here $L=\ell\ge5$. Otherwise $L+c-1\le\ell+c/2$ forces $c=0$ and $\ell=4$, and $G[F]$ would be a factor-critical graph of order four. Hence $|W|=\ell+1$. If $c\ge1$, then $\delta(G[W])\ge\ell+c-3\ge(\ell+1)/2$. By Dirac's theorem~\cite{Dirac}, $G[W]$ has a Hamilton cycle. If $c=0$, then $G[W]$ is factor-critical. In either case $G[W]$ has a matching missing at most one vertex. Thus $o(G[W\sm X])\le b+1$, and the bound is $b$ when $\ell$ is odd.

Choose an edge $xy$ of $G[F]$ whose ends have no common nonneighbour in $F\cup T$. Indeed, the missing edges in $G[F]$ form a matching. If an edge is missing, take one of its ends and any neighbour of that end in $F$. If $G[F]$ is complete and no such choice is possible, all vertices of $F$ miss the same vertex of $T$, contradicting the minimality of $T$.

For $e=xy$, put $h=|(F\cup T)\sm X|$. Then $r=\ell-1-h+b$. All $h$ vertices belong to $D_{x}\cup D_{y}$, at most two to each, since all but the corresponding end are nonadjacent to the opposite end. If $h\le3$, then $o(G[W\sm X])\ge r\ge\ell-4+b$. This exceeds $b$ when $\ell=5$ and exceeds $b+1$ when $\ell\ge6$. If $h=4$, each of $D_{x},D_{y}$ contains two of the four vertices and hence an odd number of vertices of $W$. Each therefore contains an odd component of $G[W\sm X]$, in addition to the $r$ odd components already in $W$. Thus $o(G[W\sm X])\ge r+2\ge b+2$, again a contradiction.
\end{proof}

\subsection{A largest set violating the odd component bound}

Since $G$ is not $p$-factor-critical, some $p$-set has a complement inducing a graph without a perfect matching. By Lemma~\ref{lem:tutte}, there is a set $Y$ with $|Y|\ge p$ and $o(G-Y)>|Y|-p$. Choose such a $Y$ of maximum cardinality. Put $s=|Y|-p$ and $R=V(G)\sm Y$.

By parity, $o(G[R])\ge s+2$. Moving one vertex from $R$ to $Y$ decreases the number of odd components by at most one. Thus maximality gives $o(G[R])=s+2$ and excludes even components, since moving a vertex of an even component would increase the number of odd components. Moreover, every component of $G[R]$ is factor-critical. Indeed, if a component $H$ has a vertex $v$ for which $H-v$ has no perfect matching, Lemma~\ref{lem:tutte} and parity give a set $Z\subseteq V(H)\sm\{v\}$ with $o(H-v-Z)\ge|Z|+2$. Adding $Z\cup\{v\}$ to $Y$ would then give a larger violating set.

\begin{lemma}\label{lem:large}
For this choice of $Y$, we have $s=0$.
\end{lemma}

\begin{proof}
Suppose $s\ge1$ and put $t=\ell-s$. Since $s+2\le\alpha(G)\le\ell$, we have $t\ge2$. A $k$-matching in $G[Y]$ would leave only $s$ vertices of $Y$ available to match into the $s+2$ odd components of $G[R]$, contrary to $k$-extendability. Thus $\nu(G[Y])\le k-1$. By Lemma~\ref{lem:berge}, there is a set $Z\subseteq Y$ with $o(G[Y\sm Z])\ge |Z|+s+2$. In particular $|Z|\le t-2$ by the independence number bound.

We have $|R|=s+2t$ and $\delta(G[R])\ge\delta(G)-|Y|\ge\max\{2-s,t-3\}$. If $t\ge4$, then $(s+2)(t-2)\le s+2t$, so $s(t-3)\le4$. Thus $t\le7$. For $t=4,5$ each component has at least three vertices, and for $t=6,7$ at least five. Comparing these bounds with $|R|=s+2t$ excludes $t=6$ and gives the last four rows below. A factor-critical graph of order three is a triangle, and for $t=7$ the minimum degree forces each component of order five to be complete. For $t=2,3$, we must have $s\ge2$, since $s=1$ would require at least nine vertices in $R$. If $t=2$, the $\ell$ components have $\ell+2$ vertices in total. If $t=3$, the $\ell-1$ components have $\ell+3$ vertices in total, so the nontrivial components are two triangles or one graph of order five.

\begin{center}
\begin{tabular}{@{}cccl@{}}
\toprule
$t$ & $s$ & $\ell$ & $G[R]$\\
\midrule
$2$ & $\ell-2$ & $\ge4$ & $K_{3}\cup(\ell-1)K_{1}$\\
$3$ & $\ell-3$ & $\ge5$ & $2K_{3}\cup(\ell-3)K_{1}$ or $H\cup(\ell-2)K_{1}$\\
$4$ & $1$ & $5$ & $3K_{3}$\\
$5$ & $1$ & $6$ & $2K_{3}\cup H$\\
$5$ & $2$ & $7$ & $4K_{3}$\\
$7$ & $1$ & $8$ & $3K_{5}$\\
\bottomrule
\end{tabular}
\end{center}
Here $H$ denotes a factor-critical graph of order five. In each case we shall choose adjacent vertices $x\in R$ and $y\in Y$. By Lemma~\ref{lem:forcing}, some $k$-matching $M$ forces $xy$. Fix a perfect matching $P$ containing $M$ and let $P_{0}=P\sm M$. Write $a,b,q$ for the numbers of edges of $P_{0}$ in $G[Y]$, in $G[R]$ and between $R$ and $Y$, respectively. Then $a+b+q=\ell$, $a\le k-1$ and $q\ge\max\{1,s+2-k\}$, since $P$ has at least $s+2$ crossing edges. All exchanges below preserve $M$ and avoid $xy$. In particular, if $cu\ne xy$ is a crossing edge of $P_{0}$ with $c\in R$, at least one of $xu,yc$ is absent.

\medskip
\noindent\textbf{Case 1.} $t=2$.

Here $Z=\varnothing$. Since $o(G[Y])\ge\ell$ and $\alpha(G)\le\ell$, the graph $G[Y]$ consists of $\ell$ complete graphs of odd order. As $|Y|=p+\ell-2<3\ell$, one is trivial. Thus $p+L-3\le |R|=\ell+2$, forcing $k=2$. Both sides induce $K_{3}\cup(\ell-1)K_{1}$. Choose $x,y$ isolated on their respective sides and adjacent in $G$. This is possible since each misses at most one vertex on the opposite side and none if $\ell=4$.

Since $q\ge\ell-2$, the only remaining possibility is $\ell=5$, $q=3$ and two other crossing edges $cu,dv\in P_{0}$ with $c,d\in R$ and $yc,xv\notin E(G)$. Indeed, each missing edge at $x$ or $y$ prevents at most one exchange with $xy$. The number of crossing edges in $P$ is at least $s+2=5$ and at most $q+k=5$, so both edges of $M$ are crossing edges. If $c$ is isolated in $G[R]$, it misses only $y$ in $Y$, and we replace $xy,cu,dv$ by $xu,cv,dy$. Otherwise $c$ belongs to the triangle. The four isolated vertices account for four crossing edges, so the other two triangle vertices $c',c''$ are matched together in $P_{0}$. Replace $xy,cu,c'c''$ by $xu,cc',yc''$.

\medskip
\noindent\textbf{Case 2.} $t=3$.

Here $|Z|\le1$, $|Y|=p+\ell-3$ and $|R|=\ell+3$. If $k\ge4$, then $\delta(G[Y\sm Z])\ge p-6-|Z|\ge1$, so its odd components require at least $3(\ell-1)>|Y|$ vertices. Thus $k\le3$.

Take $x$ isolated in $G[R]$. Then $x$ is adjacent to all of $Y$. Choose $y\in Y$ with a neighbour in every component of $G[R]$. For $k=2$, all isolated vertices are adjacent to all of $Y$, and we need only meet the nontrivial components. Choose one vertex from each nontrivial component. Each misses at most its degree in $G[R]$ vertices of $Y$, so together they miss at most four. Since $|Y|\ge6$, they have a common neighbour $y\in Y$. For $k=3$, choose $y$ isolated in $G[Y]$ if possible. Otherwise $|Z|=1$, since $3(\ell-1)>|Y|=\ell+3$. Then $G[Y\sm Z]$ has at least $\ell$ odd components and independence number at most $\ell$, so it is $K_{3}\cup(\ell-1)K_{1}$. Choose $y$ isolated in $G[Y\sm Z]$. In either case $d_{Y}(y)\le1$, and $\delta(G)\ge |R|$ implies that $y$ misses at most one vertex of $R$. Hence it meets every component, including all isolated vertices.

We claim that $M$ meets every component of $G[R]$ other than $\{x\}$. Suppose that $H'$ is a component disjoint from $V(M)\cup\{x\}$. Take a neighbour $v$ of $y$ in $H'$ and a perfect matching $Q$ of $H'-v$. Put $N=P\cap E(H')$. If $N$ misses $v$, put $c=v$ and $N'=N$. Otherwise the path of $N\triangle Q$ starting at $v$ begins with an edge of $N$ and ends at a vertex $c$ missed by $N$, since $Q$ covers every other vertex. Let $N'$ be obtained by exchanging the edges of $N$ and $Q$ on this path. In either case $N'$ covers exactly $(V(N)\cup\{c\})\sm\{v\}$, and the mate $u$ of $c$ in $P$ lies in $Y$. Replacing $N\cup\{xy,cu\}$ by $N'\cup\{xu,yv\}$ gives a perfect matching containing $M$ and avoiding $xy$.

No edge of $M$ meets two components of $G[R]$. Thus $3\ge k\ge s+1=\ell-2\ge3$. Equality forces $k=3$, $\ell=5$ and exactly one edge of $M$ meeting each of the three components other than $\{x\}$. In particular $M$ has no edge in $G[Y]$. Hence at least $8-3=5$ vertices of $Y$ are covered by $P_{0}$, giving $2a+q\ge5$. Also $q\le2$ since $x$ is adjacent to all of $Y$ and $y$ misses at most one vertex of $R$.

If $y$ has a unique neighbour $z$ in $Y$, then $Z=\{z\}$. An edge $zw\in P_{0}$ with $w\in Y$ would allow us to replace $xy,zw$ by $xw,yz$. Thus all $a$ edges lie in the triangle of $G[Y\sm Z]$, giving $a\le1$ and $2a+q\le4$, a contradiction.

Hence $y$ is isolated in $G[Y]$ and is adjacent to every vertex of $R$. Thus $q=1$, and $a=b=2$ since $a\le k-1=2$ and $b\le\nu(G[R])\le2$. Let $U\subseteq R$ and $D\subseteq Y$ be the sets of four vertices covered by the edges of $P_{0}$ internal to the respective sides. An edge between them would let us match its ends together and their former mates to $y$ and $x$, respectively. Hence $E(U,D)=\varnothing$. Each vertex of $U$ has at least $8-4=4$ neighbours in $R$. By the table, all of $U$ must lie in a single component of order five. Thus $|N(U)|\le1+4=5$, contradicting $\kappa(G)\ge6$ by Lemma~\ref{lem:cutbound}.

\medskip
\noindent\textbf{Case 3.} $t\ge4$.

Choose $x$ in a complete component of $G[R]$. We specify $x,y$ more precisely for the last four rows of the table.

\begin{enumerate}
\item If $G[R]=3K_{3}$, every vertex of $R$ misses at most one vertex of $Y$. Choose $xy$ so that $y$ misses at most one vertex of $R$ and any vertex of $Y$ missed by $x$ is missed by at most four vertices of $R$. Indeed, at most nine edges are missing and $|Y|\ge5$, so at least one vertex of $Y$ satisfies the condition on $y$. If a vertex $y'$ of $Y$ is missed by at least five vertices of $R$, it is unique. Choose $x\in R$ adjacent to $y'$, which is possible since $d_{G}(y')>p$. At most four missing edges end in $Y\sm\{y'\}$, so at least two choices for $y$ remain, one adjacent to $x$. If no such $y'$ exists, choose $y$ first and take any neighbour $x\in R$.

Here $q\le2$. Indeed, if $q\ge3$, the only way to prevent a two-edge exchange is to have exactly two further crossing edges $cu,dv$ of $P_{0}$ with $c,d\in R$ and $yc,xv\notin E(G)$. Since $c$ misses only $y$, we can use $xu,cv,yd$ in place of $xy,cu,dv$.

\item If $G[R]=2K_{3}\cup H$, both triangles are complete to $Y$ and each vertex of $H$ misses at most two vertices of $Y$. Take $x$ in the first triangle and choose $y$ with as many neighbours in $H$ as possible. At most ten edges are missing between $Y$ and $V(H)$, so $y$ misses at most two vertices of $R$ for $k=2$ and at most one for $k\ge3$. Every crossing edge of $P_{0}$ other than $xy$ has its $R$-end in $H$ and that end is nonadjacent to $y$. Thus $q\le3$ for $k=2$ and $q\le2$ otherwise.

\item If $G[R]=4K_{3}$ or $3K_{5}$, the minimum degree bound gives all edges between $R$ and $Y$. Take any $x\in R,y\in Y$. Then $q=1$.
\end{enumerate}

In all three cases $P_{0}$ has no edge internal to the component of $x$. Otherwise $y$ could be matched to one end of that edge and $x$ to the other. Hence $b\le\nu(G[R])-1=t-2$ and $a\ge s+2-q$. In particular $a\ge1$ unless $G[R]=2K_{3}\cup H$, $k=2$ and $q=3$. Even then $a=0$ would imply that $M$ covers $|Y|-q=2$ vertices of $Y$. The two other vertices of the first triangle must also be covered by $M$, since every crossing edge of $P_{0}$ other than $xy$ meets $H$. Thus $M$ misses the second triangle, which would require a crossing edge of $P_{0}$ there, a contradiction.

We also have $b\ge1$. Otherwise $\ell-q=a\le k-1\le\ell-2$, so $q\ge2$. The possibility $q=3$ would require $k=2$ and $\ell=6$, contradicting $a\le1$. Thus $q=2$, $k=\ell-1$ and $a=k-1$. The $a$ edges form a maximum matching of $G[Y]$. Since $d_{Y}(y)\ge p+\ell-3-|R|=\ell+s-5\ge1$ and the vertices missed by a maximum matching are independent, one of these edges $uv$ satisfies $yu\in E(G)$. If $xv\in E(G)$, replace $xy,uv$ by $xv,yu$. Otherwise we are in \textup{(i)}. For the other crossing edge $cw\in P_{0}$ with $c\in R$, we have $xw\in E(G)$, so $yc\notin E(G)$ and $cv\in E(G)$. Use $yu,xw,cv$ in place of $xy,uv,cw$.

Now take $uv,wz\in P_{0}$ with $u,v\in Y$ and $w,z\in R$. In \textup{(i)} and \textup{(iii)}, consider the bipartite graph of edges between $\{x,w,z\}$ and $\{y,u,v\}$ with $xy$ deleted. The degrees on the first side are at least $1,2,2$, respectively, so every proper subset of that side satisfies Hall's condition. A perfect matching would replace $xy,uv,wz$. Thus Hall's theorem~\cite{Hall} forces an isolated vertex on the second side. Since $y$ is adjacent to at least one of $w,z$, this vertex is $u$ or $v$. Thus \textup{(iii)} is impossible. In \textup{(i)} every edge of $P_{0}$ in $G[Y]$ must contain the unique nonneighbour of $x$ in $Y$, say $u$. Hence $a=1$, and both ends of every edge of $P_{0}$ in $G[R]$ miss $u$. Since $b=5-a-q\ge2$, at least $2b+1\ge5$ vertices of $R$, including $x$, miss $u$, contrary to our choice of $x$.

In \textup{(ii)}, if $wz$ lies in the second triangle, we can replace $xy,uv,wz$ by $xu,wy,zv$. As every crossing edge of $P_{0}$ except $xy$ meets $H$, the remaining five vertices of the two triangles are covered by $M$. Consequently $k\ge3$ and $q\le2$. All $b$ edges lie in $H$, so $b\le2$ and $a\ge2$. We may assume $yw\in E(G)$ since $y$ misses at most one vertex of $H$. The vertex $z$ misses at most two vertices of $Y$ and therefore has a neighbour among the $2a\ge4$ ends of the edges of $P_{0}$ in $G[Y]$. Choose $uv$ so that $zu\in E(G)$. Replacing $xy,wz,uv$ by $yw,zu,xv$ gives the final contradiction.
\end{proof}

\subsection{Deleting exactly \texorpdfstring{$p$}{p} vertices}

\begin{proof}[Completion of the proof of Theorem~\ref{thm:bound}]
By Lemma~\ref{lem:large}, $T=Y$ has size $p$ and $G-T$ consists of two factor-critical components. By Lemma~\ref{lem:cutbound}, $T$ is a minimum vertex cut and these components have vertex sets $F,W$ with $|F|=|W|=\ell$, where $\ell\ge5$ is odd. Every vertex of $T$ has a neighbour in each of $F,W$. As $\delta(G)\ge p+\ell-3$, each vertex of $F$ has at most two nonneighbours in $F\cup T$, and the analogous statement holds for $W$.

For any edge $e=xy$ with $x\in F$, take $X,r,D_{x},D_{y}$ as in Section~\ref{subsec:cut}. Write $b=|W\cap X|$, $d=|T\sm X|$ and $h=|(F\cup T)\sm X|$. Then $r=\ell+b-h$. As in the proof of Lemma~\ref{lem:cutbound}, every component of $G-e-X$ meeting $W$ contains at least $d-b$ vertices of $T$. If $b>0$, then $o(G[W\sm X])\le b-1$ by factor-criticality. In particular, if any component of $G-e-X$ lies entirely in $W$, then $b\ge d$ and $d\le2$, since each of its vertices misses every vertex of $T\sm X$.

\medskip
\noindent\textbf{Claim 1.} There is no edge $xy$ in $G[F]$ such that each end has at most one nonneighbour in $F$, the two ends have no common nonneighbour in $F$, and they have at most one common nonneighbour in $T$.

Suppose there is such an edge and take $e=xy$. Then $F\sm X\subseteq D_{x}\cup D_{y}$, and each of $D_{x},D_{y}$ contains at most two vertices of $F$. Put $j=|(T\sm X)\sm(D_{x}\cup D_{y})|$. These $j$ vertices are common nonneighbours of $x$ and $y$, so $j\le1$. The vertex $y$ also misses every vertex of $D_{x}\sm\{x\}$. Hence $|D_{x}\cap(F\cup T)|\le3-j$, and similarly for $D_{y}$. Adding gives $h+j\le6$.

If $b=0$, then $W$ and $T\sm X$ lie in a single component of $G-e-X$. If this component contains one end of $e$, we have $r=0$. The component containing the other end lies in $F$, has odd order and has at most two vertices. It is therefore trivial, giving $h\le4$, contrary to $h=\ell$. If the component containing $W$ contains neither end, both components containing the ends are trivial. Hence $h=2+j\le3$ and $r\le1$, contrary to $r=\ell-h\ge2$.

Suppose $b>0$. Of the $r$ other odd components, at most $j$ meet $T$, and the rest lie entirely in $W$. Thus $r\le b-1+j$, giving $6\ge h+j\ge\ell+1\ge6$. Equality holds throughout. In particular $\ell=5$, each of $D_{x},D_{y}$ contains $3-j$ vertices of $F\cup T$, and $b-1$ odd components lie entirely in $W$. If $j=1$, each of $D_{x},D_{y}$ contains an odd number of vertices of $W$ and hence a further odd component of $G[W\sm X]$, which is impossible.

Thus $j=0$. A vertex of $F\sm X$ other than $x,y$ would miss all three vertices of $F\cup T$ in the component containing the opposite end. Hence $F\sm X=\{x,y\}$, $d=4$, and each of $D_{x},D_{y}$ contains two vertices of $T$. Since $d>2$, no component lies entirely in $W$. Thus $b-1=0$. But $W\sm X$ is then nonempty, and each component meeting it must contain at least $d-b=3$ vertices of $T$, a contradiction. This proves Claim~1.

\medskip
\noindent\textbf{Claim 2.} Some $x\in F$ is adjacent to every vertex of $T$, and some $y\in T$ is adjacent to every vertex of $F$.

Consider $H=\overline{G[F]}$. We have $\Delta(H)\le2$. In $G$, a vertex of degree two in $H$ is adjacent to all of $T$, and a vertex of degree one in $H$ misses at most one vertex of $T$.

If $H$ has an isolated vertex, it has no vertex of degree one, since such a pair would give an edge forbidden by Claim~1. Any two isolated vertices of $H$ must have the same two nonneighbours in $T$, again by Claim~1. Thus the isolated vertices of $H$ collectively miss at most two vertices of $T$, even if there is only one isolated vertex. They cannot account for all of $F$, since then a vertex of $T$ would have no neighbour in $F$. Hence $H$ has a vertex of degree two.

If $H$ has no isolated vertex, its components are paths and cycles. There is at most one path component, since an end from each of two distinct paths would give an edge forbidden by Claim~1. Thus at most two vertices have degree one and all others have degree two. In both cases there is a vertex of degree two in $H$, and at most two vertices of $T$ fail to be adjacent to all of $F$. This proves Claim~2 since $|T|=p\ge4$.

\medskip
Take $e=xy$ as in Claim~2. Then $T\sm(X\cup\{y\})\subseteq D_{x}$ and $F\sm(X\cup\{x\})\subseteq D_{y}$. All vertices of the latter set are nonadjacent to $x$, so there are at most two of them. Hence $h\le3+d$ and $r\ge\ell-3+b-d\ge2+b-d$. The $r$ odd components other than those containing $x$ and $y$ lie entirely in $W$.

If $r>0$, one of these components lies entirely in $W$, so $b\ge d\ge1$ and $d\le2$. It follows that $b-1\ge o(G[W\sm X])\ge r\ge2+b-d\ge b$, a contradiction.

We conclude that $r=0$ and $d\ge b+2$. Since $D_{y}$ contains only one vertex of $T$, it cannot meet $W$. If $D_{y}=\{y\}$, then $d_{G}(y)\le |X|+1=p+1$, a contradiction. By parity, $D_{y}$ therefore consists of $y$ and two vertices of $F$. Each of the latter misses $x$ and the $d-1$ vertices of $T\sm(X\cup\{y\})$. Consequently $d\le2$ and $b=0$. But $y$ has a neighbour in $W$, contradicting $D_{y}\cap W=\varnothing$. This proves Theorem~\ref{thm:bound}.
\end{proof}

{\renewcommand{\baselinestretch}{1.0}}
\end{document}